\documentclass[11pt]{article}
\usepackage[a4paper,margin=27mm]{geometry}
\usepackage[T1]{fontenc}
\usepackage{lmodern,microtype,amsmath,amssymb,amsthm,mathtools,xurl,booktabs,array}
\usepackage[numbers]{natbib}
\usepackage[colorlinks=true,allcolors=blue]{hyperref}
\newtheorem{theorem}{Theorem}[section]
\newtheorem{lemma}[theorem]{Lemma}
\newtheorem{proposition}[theorem]{Proposition}
\newtheorem{corollary}[theorem]{Corollary}
\newcommand{\F}{\mathbb F}
\newcommand{\tr}{^{\mathsf T}}
\newcommand{\Id}{\mathrm{Id}}
\newcommand{\End}{\operatorname{End}}
\newcommand{\Trace}{\operatorname{tr}}
\title{Algebraic Reachability:\\Control Topology, Exact Distances, and Orbit Representations}
\author{Yiming He\\ City University of Hong Kong\\ \texttt{yiminhe6-c@my.cityu.edu.hk}}
\date{29 October 2026}
\begin{document}
\maketitle
\begin{abstract}
Local algebraic transitions can have simple individual descriptions while
long-range transport retains unbounded orbit distances. We study this
separation through a classification of control topology and an exact
analysis of the linear transport that occurs at its boundary.
A fixed finite simple control graph has a connected-pair path bound
uniform over all compatible local Mal'tsev data if and only if it is a
linear forest. In the positive case $8|V(H)|^2$ suffices, and quadratic
order is necessary; every other control admits finite binary affine
instances of unbounded distance. A three-leaf star already realizes any
invertible linear orbit with an exact metric scale.
For guarded subgroup actions we identify the additional condition that
makes every action subfamily have coset components: acyclicity of the
action-dependency graph. The resulting component scan coexists with sharp
exponential general-source and linear zero-component distance bounds.
For an arbitrary linear relation, we then give an all-endpoint exact
distance normal form: bounded-height transient words, two affine tails,
and an invertible quotient orbit. This separates component elimination
from the residual transport rather than identifying them with decision-time
bounds. An appendix proves actual algebra saturation for the cross-component
ideal of binary transvection groups and records its original-endpoint
limitations. Further boundaries retain graph isomorphism under simultaneous faithful,
absolutely irreducible, linearly primitive binary actions, and require
exponential fixed-accuracy matrix-product bond for an efficiently preparable
orbit state in every ordering of its original entry qubits.
\end{abstract}

\section{Introduction}
A reachability instance can be organized by a small control graph while
its states carry large algebraic labels. Relations on those labels are
the local transition rules. There are then three different structural
questions: can detours be eliminated, can a connected component be
described without enumerating its elements, and how much transport remains
inside that description? A component formula alone does not answer the
metric question, and a long path alone is not a decision-time lower bound.
The purpose of this paper is to identify these distinctions in exact
models and to locate the transport that survives local elimination.

\paragraph{A topology classification and its obstruction.}
Our principal classification fixes a finite simple control graph $H$ and
quantifies over all label sets and compatible sort-specific Mal'tsev
operations. There is a bound chosen before those local data on the distance
between every connected pair precisely when $H$ is a linear forest
(Theorem~\ref{net:thm:topology}). The positive bound is quadratic in the
number of control vertices, and an affine family shows that order is sharp.
Cycles give one negative mechanism; branching gives another. On the
three-leaf star, overlapping linear guards carry an arbitrary invertible
map $A$, and the original primitive distance between selected root states
is nine times the undirected $A$-orbit distance
(Theorem~\ref{net:thm:star}). Thus a tree control can retain linear orbit
transport even though every local rule is affine.

\paragraph{Elimination does not imply short transport.}
A return through a linear edge induces a guarded subgroup translation.
For these actions the relevant dependency graph has actions, rather than
control vertices, as vertices. An edge tests whether one whole translation
subgroup is contained in another action's guard. We prove an exact
hereditary criterion: all action subfamilies have coset components if and
only if this graph is acyclic (Theorem~\ref{guard:thm:guard_dag}).
A single topological scan describes any source component. Nevertheless,
the sharp general-source distance bound is $2^m-1$, whereas the zero
component has the sharp bound $2m-1$. These conclusions explain why a
compact component description and a short path are different requirements.
The action graph is not a substitute for the control graph in the first
classification.

\paragraph{The exact remaining linear metric.}
The star obstruction raises a concrete second question: what remains of
an exact path metric when the transport is a linear relation rather than
an invertible map? We answer it over the original field, without a
core-entry assumption on the endpoints. A reducing core carries the
invertible quotient; transient shift blocks retain the order of signs
in a walk. Short entry costs determine two affine tails in net displacement,
and a five-register recognizer handles the finite middle band
(Theorem~\ref{rel:thm:fixed_net_metric}). For the graph of an invertible
map the transient part vanishes, so this analysis specializes to the
orbit metric appearing in the star. For singular relations it also covers
components disjoint from the core. Over a finite field only two representatives
of the quotient exponent progression are needed outside the middle band.
The logarithmic distance-oracle bound counts queries, not all bit operations.

\paragraph{A separate saturation mechanism.}
Appendix~\ref{app:rankone} supplies a complementary algebraic example
of what exact elimination must retain. For binary rank-one generators,
the monomials crossing interaction strongly connected components span an
ideal $I$ for which $1+I$ lies in the actual generated group and is the
exact quotient kernel. The resulting subgroup orbits are affine, but the
remaining quotient acts on those affine sets; passing to vectors modulo
$IV$ can lose the original query. This appendix is not used to prove the
control classification or to identify the three different dependency
graphs. Its complete proof is retained to separate actual group saturation
from an associative-algebra relaxation.

\paragraph{Global compatibility under stronger group promises.}
Appendix~\ref{app:primitive-gi} gives a complementary endpoint boundary:
graph isomorphism persists in a canonical two-generator binary action that
is faithful, absolutely irreducible and linearly primitive. The carrier is
a classical Specht module. We prove the simultaneous promises and give
both coordinate-bound reductions, rather than treating an ambient group
classification as an endpoint algorithm. This result is independent of the
local-control classification.

\paragraph{Orbit recognition and tensor-description size.}
Appendix~\ref{app:mps} examines a distinct obstruction to succinct orbit
representations. The uniform permutation-matrix state is efficiently
preparable, and its underlying orbit is easy to recognize. We prove that
every balanced cut of its original entry qubits has largest Schmidt weight
at most $2e^{-n/512}$. Fixed-fidelity open-boundary matrix-product states
therefore need exponential bond in every original-bit order. The state and
preparation are classical; the stated bound controls approximation, beyond
an exact row-cut or decision-diagram lower bound. This does not identify
tensor-description size with general certificate complexity.

\subsection{Related work and scope of the contribution}
Difunctionality and its rectangle characterization are classical relation
algebra; see Backhouse~\citep{backhouse}. Mal'tsev preservation implies
rectangularity, and Mal'tsev digraphs have substantial classical structure
\citep{cejn,kazda}. The control classification here allows different
operations on different sorts and asks for a primitive-distance bound
independent of every label set. This is distinct from bounded path duality
for constraint satisfaction and linear Datalog \citep{dalmau05}. Our
all-interval detour criterion is the interface connecting rectangular
products to arbitrary internal-source paths.

Permutable equivalence and associable ST-relations underlie the translation
mechanism \citep{dras72,yan98}. The new characterization is the necessity
and sufficiency of action-dependency acyclicity under every deletion of
actions. The exponential sharpness example realizes the classical Chinese
Rings path with homogeneous binary guards \citep{rings}; we do not claim a
new Gray-code phenomenon. Planning causal graphs use variables as vertices
\citep{jonsson}, unlike the inclusion graph used here.

Kronecker and Jordan-like descriptions of linear relations provide the
background for the stable core and shift blocks \citep{btw,bstw}.
Reilly's work on free monogenic inverse semigroups supplies related
signed-word structure \citep{reilly}. We do not claim a new canonical
classification. Our metric contribution is the original-endpoint word
analysis, its order-sensitive transient recognizer and exact tails. The
reducing proof is included over arbitrary fields so that a complex-field
reference is not silently used as a finite-field argument.

For the appendix, transvection graphs and cycle weights are established
tools \citep{halasi2021,ghs2022,eberhard2024}. Eberhard's strongly connected
splitting results, notably Propositions4.3 and4.5, impose additional section
and nondegeneracy hypotheses. The appendix instead identifies the crossing
ideal for arbitrary components. Fleischmann's work concerns unipotent
transvection groups \citep{fleischmann2014}; elementary product identities
are also recorded by Horan and Fleischmann \citep{horan2019}, published
Lemma2.4. The acyclic case is proved as a foundation for the crossing-ideal
argument; the group-theoretic ingredients are used directly, with
self-contained proofs.

All main results below concern precisely defined mathematical paths and
components. Primitive network steps, guarded actions, and signed linear
relation steps have different costs; the explicit bridges specify their
metric scales. Existence statements do not imply a polynomial-time solver
for arbitrary succinct input relations. The general binary matrix-group
NONORBIT problem and its short-NO question remain unresolved.

\paragraph{Organization.}
Sections~\ref{sec:control-start}--\ref{sec:control-end} prove the topology
classification and its sharpness. Sections~\ref{sec:guard-start}--\ref{sec:guard-end}
identify the guarded-action elimination criterion. Sections~\ref{sec:relation-start}--\ref{sec:relation-end}
resolve the exact signed metric of a linear relation. Appendix~\ref{app:rankone}
contains the binary-transvection saturation result.

\section{Local networks and the classification}\label{sec:control-start}
Let $H$ be a finite simple undirected graph. At a control vertex $v$, a
feasible type $F_v$ carries a horizontal equivalence $E_v$. A vertical
relation $R_{uv}\subseteq F_u\times F_v$ is assigned to each oriented
control edge, with $R_{vu}=R_{uv}^{\mathsf T}$. A state is $(v,x)$ with
$x\in F_v$. Each horizontal or vertical move costs one primitive step.
Types and relations may be empty. Compatible local Mal'tsev data consist
of operations $p_v$ on the feasible types, satisfying the two Mal'tsev
identities and preserving each horizontal and paired vertical relation.
The types may be infinite; finite affine data form a special case.

Call $H$ \emph{uniformly certificate-bounded} for a class of local data if
there is $B_H<\infty$ such that every network in the class has a path of
length at most $B_H$ between every pair of connected feasible states.
The bound must be independent of label dimension, domain size and relation
encoding. This is a property of connected pairs, not the diameter of a
disconnected graph.

For the finite binary witness class, all labels lie in a common $\F_2^d$.
Each domain and vertical relation is specified by a finite list of affine
equations. Horizontal equivalence is equality of a linear readout $L_vx$
on the domain. We call these \emph{binary affine row networks}; inconsistent
equations may specify empty domains or relations. The dimension $d$ is
arbitrary, including zero.

\begin{theorem}[Uniform certificate boundary]\label{net:thm:topology}
For a fixed finite simple control graph $H$, the following are equivalent:
\begin{enumerate}
\item $H$ is a disjoint union of paths, including isolated vertices;
\item $H$ is uniformly certificate-bounded for compatible local Mal'tsev data;
\item $H$ is uniformly certificate-bounded for binary affine row networks
      of arbitrary finite dimension.
\end{enumerate}
In the positive case, $8|V(H)|^2$ is a valid bound, with bound zero when
$H$ has no vertices.
\end{theorem}

The uniform bound concerns connected pairs, with the bound chosen before all local data.

\section{Removing boundary detours}
Consider layers $0,\ldots,N$, with feasible sets $F_i$. At layer $i$, an
equivalence relation $E_i$ permits horizontal moves. A relation
$V_i\subseteq F_i\times F_{i+1}$ permits moves between successive layers.
Every move may be traversed in either direction. Feasible sets and vertical
relations may be empty. The sets need not have a common ambient domain.
Composition is in path order: $(AB)(x,z)$ means
$\exists y\,A(x,y)\wedge B(y,z)$.

Let $T_{ij}$ be actual reachability from layer $i$ to layer $j$ inside the
induced interval $[i,j]$, and put
\[
 M_{ii}=E_i,\qquad
 M_{ij}=E_iV_iE_{i+1}\cdots V_{j-1}E_j\quad(i<j).
\]
Thus $M_{ij}$ describes crossings with no downward vertical move.
A relation $R$ is \emph{difunctional} if $RR\tr R=R$. Equivalently,
$R(x,b),R(a,b),R(a,y)$ imply $R(x,y)$.

\begin{theorem}[Boundary detour criterion]\label{net:thm:criterion}
For every relational chain, the following statements are equivalent:
\begin{enumerate}
\item $T_{ij}=M_{ij}$ for every $0\le i\le j\le N$;
\item $M_{ij}$ is difunctional for every $0\le i\le j\le N$.
\end{enumerate}
\end{theorem}
\begin{proof}
Every true crossing relation is difunctional: concatenate a crossing, the
reverse of a second crossing with the same upper endpoint, and a third
crossing with the same lower endpoint as the second. The resulting walk
stays in the same interval. The reverse inclusion in $TT\tr T=T$ uses
the same pair three times. This proves necessity.

For sufficiency, induct on $j-i$. At width zero, horizontal equivalence
gives $T_{ii}=E_i$. Fix a positive width and assume the conclusion on all
shorter intervals. Idempotence of the horizontal equivalences gives
\begin{equation}\label{net:eq:factor}
 M_{ij}=M_{ih}M_{hj}\qquad(i\le h\le j).
\end{equation}
A portion of a walk that returns to the left boundary without visiting
the right boundary lies in $T_{ih}T_{ih}\tr$ for some $h<j$: split it at
a highest visited layer. The induction hypothesis and
\eqref{net:eq:factor}, with $A=M_{ih}$ and $B=M_{hj}$, give
\[
 (T_{ih}T_{ih}\tr)M_{ij}=AA\tr AB=AB=M_{ij}.
\]
Returns at the right boundary are absorbed in the same way, using
difunctionality of $M_{hj}$. These formulas include returns staying in a
single boundary layer.

A crossing that has no interior visit to either outer boundary is a
vertical edge when $j=i+1$. Otherwise it consists of a vertical edge,
a crossing in $[i+1,j-1]$, and a final vertical edge. The induction
hypothesis places it in $M_{ij}$ after inserting the endpoint horizontal
identities. A general boundary-to-boundary walk splits at its successive
visits to the two boundaries. The return portions are absorbed by the
preceding identities. The remaining crossings alternate in direction,
with an odd number of crossings. Difunctionality of $M_{ij}$ absorbs
each additional forward--reverse--forward triple. Hence $T_{ij}\subseteq
M_{ij}$. A product witness is itself a monotone walk, proving the other
inclusion.
\end{proof}

The criterion quantifies over all subintervals. The proof uses both
shorter-interval products, to absorb returns, and the current product, to
absorb repeated crossings. It does not provide a test of one product alone.
Difunctionality and its rectangle characterization are classical relation
algebra; see, for example, Backhouse~\cite{backhouse}, Theorem 163.

\begin{corollary}[Compatible local Mal'tsev operations]\label{net:cor:maltsev}
Suppose each $F_i$ carries an operation $p_i$ satisfying
$p_i(x,y,y)=x$ and $p_i(y,y,z)=z$, and all horizontal and vertical
relations are preserved by the corresponding paired operations.
Then $T_{ij}=M_{ij}$ on every interval.
\end{corollary}
\begin{proof}
Composition preserves the paired operations: apply the operation to the
three middle witnesses. Applying it to $(x,b),(a,b),(a,y)$ proves
difunctionality. Thus all products satisfy Theorem~\ref{net:thm:criterion}.
This argument uses the operation of each endpoint sort separately and
requires no common inhabited carrier.
\end{proof}
\section{Components from an internal source}
Assume the equivalent conditions of Theorem~\ref{net:thm:criterion}. This
section specifies an oracle procedure on the semantic product $M_{pj}$.
Let the source be $s=(h,\alpha)$. Maintain an interval $[p,j]$ containing
$h$ and labels $c\in F_p$, $a\in F_j$ such that $M(c,a)$ and $s$ reaches
$(j,a)$ inside the interval, where $M=M_{pj}$. Implementing the product
by a compact data structure is an additional obligation.

\begin{lemma}[The two boundary slices]\label{net:lem:slices}
For the component $K$ of $s$ in the induced interval $[p,j]$,
\[
 K\cap F_p=\{x:M(x,a)\},\qquad
 K\cap F_j=\{y:M(c,y)\}.
\]
\end{lemma}
\begin{proof}
Both anchors belong to $K$. Membership in either displayed set supplies
a true path. Conversely, connect a boundary vertex of $K$ to the opposite
anchor inside $K$ and use $T_{pj}=M_{pj}$. This concerns the two boundary
slices; it asserts nothing about an interior slice.
\end{proof}

The left and right exit tests are, respectively,
\begin{align}
 &\exists z,x\quad V_{p-1}(z,x)\wedge M(x,a), &&p>0,\label{net:eq:left}\\
 &\exists x,y\quad M(c,x)\wedge V_j(x,y), &&j<N.\label{net:eq:right}
\end{align}
Start with $p=j=h$, $c=a=\alpha$, and $M=E_h$. A successful left test
sets $p\leftarrow p-1$, $c\leftarrow z$, and
$M\leftarrow E_{p-1}V_{p-1}M$, where the product uses the old index.
A successful right test sets $j\leftarrow j+1$, $a\leftarrow y$, and
$M\leftarrow MV_jE_{j+1}$, again using the old index. Both updates preserve
the invariant. Try the left test first, and the right test if the left
fails. After every successful update restart the tests. Terminate when
both fail in the same state; an absent boundary counts as failure.

\begin{theorem}[Component exploration]\label{net:thm:component}
This procedure makes at most $N$ successful updates and at most $2(N+1)$
exit tests. At termination, $p,j$ are the exact extreme layers of the
full source component, and $M(c,\cdot)$ is its entire top slice. If
$\operatorname{choose}$ selects the same member from equal nonempty
sets, then
\[
 \operatorname{ID}(s)=(j,\operatorname{choose}(M(c,\cdot)))
\]
is a canonical component identifier.
\end{theorem}
\begin{proof}
By Lemma~\ref{net:lem:slices}, the tests describe exactly the edges leaving
the restricted component on either side. If a path left that component
after both tests failed, its first exit from the interval would satisfy
one of the tests. Thus the restricted component is the full component.
Each successful update increases $j-p$ by one; this quantity starts at
zero and is bounded by $N$. Each iteration has at most two tests.

Sources in one component have the same top layer and the same top slice,
and therefore the same identifier. Equal identifiers exhibit a common
reachable vertex, proving the converse.
\end{proof}

\begin{theorem}[Path to a canonical representative]\label{net:thm:path_to_rep}
Under the hypotheses and interfaces of Theorem~\ref{net:thm:component},
each source has an actual path to its chosen representative of length
at most $4N^2+7N+2$, contained in layers $0,\ldots,N$.
\end{theorem}
\begin{proof}
A witness in $M_{pj}$ uses at most $2(j-p)+1$ primitive edges. During
component exploration retain a path from $s$ to the current upper anchor.
A left update does not change that path. At a right update, append
\[
 \operatorname{rev}(P(c,a))\;P(c,x)\;V_j(x,y),
\]
where each $P$ is a monotone product witness in the current interval.
At termination connect the upper anchor to the chosen representative
through the lower anchor in the same way. Each successful update costs
at most $4N+3$ edges and there are at most $N$ updates; the final connection
costs at most $4N+2$. The asserted bound follows.
\end{proof}
\begin{corollary}[Structural connected-pair paths]\label{net:cor:structural_path}
Under the equivalent conditions of Theorem~\ref{net:thm:criterion}, connected
states have an actual path of length at most $8N^2+14N+4$ inside
$[0,N]$. No supplied oracle or canonical-choice interface is needed for
this existence statement. It applies in particular to
Corollary~\ref{net:cor:maltsev}.
\end{corollary}
\begin{proof}
Choose witnesses for nonempty exit predicates, and choose from nonempty
boundary sets extensionally, using the source as the empty-set default.
The two connected sources have the same chosen representative. Concatenate
their paths from Theorem~\ref{net:thm:path_to_rep}, reversing the second.
These classical choices establish existence; they do not provide an
efficient implementation of the interfaces.
\end{proof}
\section{Quadratic distances on affine paths}
The next family has exact quadratic distance while each horizontal move
changes at most one bit.

\begin{theorem}[Quadratic affine example]\label{net:thm:quadratic}
For every $n\ge0$, there is a chain with $n+1$ layers, label domain
$\F_2^n$, affine horizontal and vertical relations, and specified source
and target whose graph distance is exactly $n(n+3)/2$. Every horizontal
move changes at most one coordinate.
\end{theorem}
\begin{proof}
Number the control sites by gates $r=0,\ldots,n$, with physical positions
\[
 g(0)=0,\qquad g(2k)=k,\qquad g(2k+1)=-(k+1).
\]
These positions are consecutive integers. Translating them gives layers
$0,\ldots,n$. Gate numbers are not layer numbers. The control edge for
gate $r>0$ joins it to gate $\max(r-2,0)$.

Every site permits every label in $\F_2^n$, with coordinates numbered
$1,\ldots,n$. At site zero the horizontal relation is equality. At gate
$r>0$ it permits exactly the pairs agreeing outside coordinate $r$.
The vertical relation on the edge for gate one is equality. On the edge
for gate $r\ge2$ it requires equal labels and coordinate $r-1$ equal to
one. These are affine equations, and each horizontal relation is an
equivalence. The source is $(0,0^n)$ and the target is $(n,1^n)$ in gate
notation.

For an upper bound, visit gates $1,2,\ldots,n$ in order and set bit $r$
at gate $r$. Before the visit to $r$, precisely the first $r-1$ bits are
one. Every edge along the unique control path to that gate has index at
most $r$, so all its guards hold. Consecutive gates $r-1,r$ are at
distance $r$. There are therefore $\sum_{r=1}^n r$ vertical moves and
$n$ horizontal moves.

For the lower bound, write $d(c,r)=|g(c)-g(r)|$ and
$S_r=r(r+3)/2$. We first record a reachable-state invariant. For each
$r\ge2$, a state at a gate in
\[
 A_r=\{r,r+2,r+4,\ldots\}\cap\{0,\ldots,n\}
\]
has bit $r-1$ equal to one. The only control edge entering this arm is
the edge for gate $r$, whose guard enforces that bit. Once inside, no
horizontal move changes bit $r-1$, since its own gate lies outside the
arm. The zero source lies outside every such arm, so induction along
the actual walk proves the invariant, including walks that reset bits.

For a state at gate $c$ with bits $b$, define
\[
 \Phi(c,b)=\max\bigl(\{d(c,0)\}\cup
       \{S_r+d(c,r):1\le r\le n,\ b_r=1\}\bigr).
\]
The source has potential zero and the target has potential at least
$S_n$. A vertical move leaves all bits unchanged and changes each
distance term by at most one. A horizontal move fixes $c$ and can change
only bit $r=c$. Removing a term cannot increase the maximum. When a
term is activated, its new value is $S_r$. For $r=1$, the old base term
is $d(1,0)=1=S_1-1$. For $r\ge2$, the invariant supplies the already
active bit $r-1$, whose term is
\[
 S_{r-1}+d(r,r-1)=S_{r-1}+r=S_r-1.
\]
Thus every primitive move increases $\Phi$ by at most one. Telescoping
over the walk gives at least $S_n=n(n+3)/2$ moves, matching the explicit
upper path. For $n=0$, the empty walk gives both bounds.
\end{proof}

\section{Branching and the negative direction}\label{sec:control-end}
Here is the branching mechanism for Theorem~\ref{net:thm:topology}.
Let $W$ be a vector space over a field $K$, and $A\in\operatorname{GL}(W)$.
Use the fixed control star with center $o$ and three leaves. The center
has domain $W^3$ and horizontal equality. At the leaves put
\[
\begin{array}{c|c}
D_1=\{(x,0,z)\}&\phi_1(x,0,z)=x+Az\\
D_2=\{(x,y,0)\}&\phi_2(x,y,0)=x+y\\
D_3=\{(0,y,z)\}&\phi_3(0,y,z)=y+z.
\end{array}
\]
The horizontal relation at leaf $i$ equates its two $\phi_i$ values;
the connector is equality restricted to $D_i$. These are homogeneous
linear domains and relations. Write
$X(a)=(a,0,0)$, $Y(a)=(0,a,0)$ and $Z(a)=(0,0,a)$.

\begin{theorem}[Fixed-star metric simulation]\label{net:thm:star}
For $a\ne0$, actual root-axis paths correspond to walks in the nonzero
three-phase transport graph
\[
 X(u)\leftrightarrow Y(u),\qquad Y(u)\leftrightarrow Z(u),\qquad
 Z(u)\leftrightarrow X(Au),
\]
with an exact factor of three in shortest primitive length. In particular,
$(o,X(a))$ reaches $(o,X(b))$ if and only if $b=A^k a$ for some
$k\in\mathbb Z$. If $a$ has least positive orbit period $r$, then for
$0\le k<r$ the original distance to $(o,X(A^ka))$ is
$9\min(k,r-k)$.
\end{theorem}
\begin{proof}
Split an actual root-to-root walk into leaf excursions. Equivalence at
a leaf merges its horizontal steps; a nontrivial excursion costs at least
three primitive edges. Thus a primitive path of length $L$ reduces to
a leaf-action word with $m$ nontrivial actions and $3m\le L$.
A shortest word of leaf actions has no stutter and
no consecutive equal leaf index. Every intermediate root label therefore
lies in the intersection of two different leaf domains, hence on an axis.
Each $\phi_i$ restricts to a bijection on either of its two axes. Same-axis
actions stutter; different-axis actions are exactly the displayed transports.
They preserve nonzeroness. Conversely each transport has a three-edge
lift through its leaf, proving the exact metric scale.

The nonzero orbit transport graph is the cycle $C_{3r}$, parametrized by
$3t\mapsto X(A^ta)$, $3t+1\mapsto Y(A^ta)$ and
$3t+2\mapsto Z(A^ta)$. Its same-phase distances give the formula.
Nonzero interior kernel vectors can belong to the zero component, but
they cannot switch leaves off an axis and thus provide no shortcut from
the selected nonzero axis component.
\end{proof}

All three domains contain zero. Their ordinary intersection nerve therefore
has a triple intersection; it is not the transport cycle. The relevant
object is transport between the nonzero overlap classes. The construction
is affine, but its general paired kernel relations are not claimed to be
Boolean majority relations.

\begin{proof}[Proof of Theorem~\ref{net:thm:topology}]
If $H$ is a linear forest, a walk stays in a single path component. For
one with $s$ vertices, Corollary~\ref{net:cor:structural_path} gives
$8(s-1)^2+14(s-1)+4\le8s^2$. An isolated vertex needs at most one
horizontal edge. This proves the stated uniform bound. The binary affine
row networks are compatible with the local operation $x-y+z$, so the
second condition implies the third.

Otherwise $H$ contains a simple cycle or a vertex of degree at least
three. For a cycle of length $\ell$, put $W=\F_2^r$ at every control
vertex, use horizontal equality, and use vertical identity except on one
edge, whose relation is the graph of the cyclic coordinate rotation $A$.
The unit vector $e_0$ has period $r$. The states labelled $e_0$ and
$A^ke_0$ at the same control are connected. Any path between them has a
signed number of seam crossings congruent to $k$ modulo $r$; hence it
has at least $\min(k,r-k)$ primitive steps, for $0\le k<r$.
At a vertex of degree at least three,
embed Theorem~\ref{net:thm:star} using the same rotation and $a=e_0$.
Unused edges, including extra edges between selected vertices, have empty
relations, and external vertices have empty domains. Each is specified by
the contradictory affine row $0=1$. Every feasible state lies in the
selected copy, and every primitive step reflects to that copy at the same
length, so neither embedding gains a shortcut. For any proposed $B_H$, take
$r=2(B_H+1)$ and $k=B_H+1$. The cycle lower bound is $B_H+1$ and the
claw lower bound is $9(B_H+1)$.
The counterexamples already use finite binary affine data.
\end{proof}

The classification above distinguishes path controls from branching even
when all local data are linear. We now isolate the return relations that
occur when an excursion leaves one sort and comes back. The next results
use an action-dependency graph; its acyclicity is a separate hypothesis
from the topology of the control graph.

\section{Guarded return actions and hereditary elimination}\label{sec:guard-start}
An action path is a finite sequence of elements of $G$ in which each
consecutive pair is related by one supplied action. Its length is the
number of such pairs. A connected component is defined by existence of
an action path, and distance is the minimum length of such a path.
Directions and guards are subgroups, so every action is symmetric and
allows equality. A family is indexed: duplicate actions and the zero
subgroup are permitted. Subfamilies are obtained by retaining a subset
of these indices, including the empty subset.

Let $G$ be an arbitrary abelian group. For finitely many additive subgroups $K_i\le D_i\le G$, let
action $i$ relate $x,y\in D_i$ when $y-x\in K_i$. Define its dependency
graph by
\[
 i\longrightarrow j\quad\Longleftrightarrow\quad K_i\not\subseteq D_j.
\]
There are no self-loops. A component is a coset if it is $x+U$ for an
additive subgroup $U$; in module instances below $U$ is a submodule.

\begin{theorem}[Hereditary coset criterion]\label{guard:thm:guard_dag}
The following are equivalent:
\begin{enumerate}
\item the dependency graph is acyclic;
\item every action subfamily has only coset components;
\item the zero component of every action subfamily is a subgroup.
\end{enumerate}
For an acyclic family, the component of a specified source is computed by
one scan in topological order: start with its singleton, and replace the
current component $C$ by $C+K_i$ exactly when $C\cap D_i\ne\varnothing$.
For submodule actions this preserves an affine description.
\end{theorem}
\begin{proof}
Use a topological order with every dependency edge pointing forward.
When action $i$ is added, $K_i\subseteq D_j$ for all previous $j$.
Translation by any $k\in K_i$ is consequently an automorphism of the
previous action graph. If its source component $C$ misses $D_i$, no new
edge leaves $C$. Otherwise choose $a\in C\cap D_i$. The edges
$a\to a+k$ join $C$ to all its translates $C+k$; their union $C+K_i$
is closed under both old and new actions. This proves the update rule.
It preserves cosets, and every subfamily inherits the order.

Conversely, take a shortest directed cycle. It has no non-successor
internal arrow, since such an arrow would close a shorter cycle.
For each cycle vertex $i$, choose
$k_i\in K_i\setminus D_{\operatorname{succ}(i)}$.
Every other selected $k_j$ lies in that successor's guard. Hence
$\sum_i k_i$ lies outside every selected guard and is a nonzero isolated
point in the cycle subfamily. Each $k_i$ is nevertheless reachable from
zero in one action. Its zero component therefore fails closure under
addition, contradicting the third assertion.
\end{proof}

The hereditary quantifier is necessary. The two coordinate-axis actions in
$\F_2^2$ have a nonaffine zero component; adding the action $D=K=V$ makes
the full graph connected without removing the old dependency cycle.
Nor does a cycle by itself imply computational hardness. Over explicitly
represented finite fields, the scan uses affine intersection and subspace
sum operations; their polynomial implementation is a separate cost proof.
It describes one queried component, not an enumeration of all components.

\begin{theorem}[Sharp action-distance bounds]\label{guard:thm:guard_metric}
For $m$ acyclic-dependency actions, every connected pair has an action path
of length at most $2^m-1$. The zero component is $\sum_iK_i$ and has
diameter at most $2m-1$ for $m\ge1$. Both uniform bounds are sharp over
$\F_2$; for $m=0$ every component is a singleton.
\end{theorem}
\begin{proof}
Suppose old components have diameter at most $L$. In a new component
$C+K_i$, take $x\in C$, $y\in C+k$ and $a\in C\cap D_i$.
An old path $x\to a$, the action $a\to a+k$, and a translated old path
$a+k\to y$ have total length at most $2L+1$. Starting with $L=0$ proves
the exponential bound. For the zero component, write $x=\sum_i a_i$ and
$y=\sum_i b_i$ in topological order. Remove $a_1,\ldots,a_{m-1}$, change
$a_m$ to $b_m$ in one action, then add $b_{m-1},\ldots,b_1$. Each step
is legal by the topological inclusions, giving $2m-1$.

For sharpness use coordinates $(t,x_1,\ldots,x_m)$, directions
$K_i=\langle e_i\rangle$, guard $D_1=V$, and, for $i\ge2$,
\[
 D_i:\quad x_1=\cdots=x_{i-2}=0,\qquad x_{i-1}=t.
\]
The dependency arrows are exactly $i\to j$ with $i<j$.
On $t=1$, these are the classical Chinese Rings moves; their graph is the
Gray path of length $2^m-1$~\cite{rings}. Indeed, the two halves distinguished
by $x_m$ are the preceding paths, joined only at their far endpoints by
the last action. More explicitly, induction starts with the single edge
for $m=1$. In either fixed-$x_m$ half, actions $1,\ldots,m-1$
give the preceding path, whose endpoints are $0$ and $e_{m-1}$.
The guard of action $m$ permits its unique changing edge exactly
when the lower coordinates equal $e_{m-1}$. Joining the two copies
at that endpoint produces one path through all $2^m$ states,
with endpoints $0$ and $e_m$. Its diameter is $2^m-1$.
The flag $t$ is preserved, so the other slice gives no
shortcut. On $t=0$, take endpoints with all lower bits one and last bit
zero or one. The unique last-bit bridge requires all lower bits zero,
giving distance $(m-1)+1+(m-1)=2m-1$.
\end{proof}

\section{Return relations and their metric interface}\label{sec:guard-end}
Guarded subgroup actions arise directly from linear relations. Suppose
$R\le V\oplus W$ is a linear subspace over a field, and set
\[
 D=\pi_V R,\qquad K=\{v:(v,0)\in R\}.
\]
A two-edge excursion from $x\in V$ through a common label of $W$ to
$x'\in V$ exists exactly when $x\in D$ and $x'-x\in K$.
For necessity, subtract the two witnesses $(x,w),(x',w)\in R$.
For sufficiency, add $(x'-x,0)$ to a witness $(x,w)\in R$.
Thus the action model describes the exact return relation of a linear
edge. This observation preserves reachability; translating action length
to primitive network length requires specifying the actual connectors
and horizontal moves.

The characterization is hereditary. A cyclic dependency graph does not
force the full action family to have a noncoset component. For example,
in $\F_2^2$ take two actions with $K_i=D_i$ the two coordinate axes.
Their zero component is the union of the axes, which is not a subgroup.
Adding the full-space action $K=D=\F_2^2$ makes the full graph connected
while retaining the original dependency cycle. The obstructing subfamily
is still present. No complexity hardness follows merely from finding
such a cycle.

For explicitly represented subspaces over a finite field, the scan can
be expressed using affine intersection and subspace sum. The theorem
specifies the resulting component exactly. A bit-complexity bound additionally requires an explicit representation
and cost model for these operations. Likewise, the
homogeneous hypothesis on the guards is part of the theorem; arbitrary
translated guards are not included.

The return-action theorem describes component closure, while the star
simulation shows that successive overlaps can retain an invertible orbit
metric. We next analyze that transport directly. Here a single linear
relation is traversed repeatedly in either direction, so the number of
signed steps is not the number of actions in the previous model.
When $R$ is the graph of an invertible $A$, these signed walks are precisely
the quotient-orbit walks used in Theorem~\ref{net:thm:star}; the network
realization there introduces the separately proved factor nine.

\section{Relations, words and the stable core}\label{sec:relation-start}
Let $K$ be any field and $V$ a vector space of finite dimension $d\ge0$.
A homogeneous linear relation is a subspace $R\le V\oplus V$.
Composition is in path order. A signed word $w=\sigma_1\cdots\sigma_L$
uses $R$ at a $+$ letter and $R\tr$ at a $-$ letter. Its prefix heights
are $h_0=0$ and $h_t=\sum_{j\le t}\sigma_j$; its net displacement is
$k=h_L$. The numbers of positive and negative letters are $n_+(w)$ and
$n_-(w)$. A realization is a sequence of actual vectors with the specified
relation at every letter. Empty words and legal equal-label steps are
included. In particular a loop can change the prescribed net displacement;
it cannot simply be deleted in a fixed-net problem.

Let $D_k(x,y)$ be the minimum length of a realized word of net $k$, and
let $D(x,y)$ be the minimum without fixing the net. Empty minima are
$\infty$. This is the usual undirected graph distance for $D$, since
adding or removing self-loops cannot improve an unrestricted shortest path.
All statements about finite minima include existence of an actual
realizing word and intermediate labels.

Put $R^0=\mathrm{Id}$ and
\[
 D_j=\operatorname{dom}R^j,\qquad I_j=\operatorname{ran}R^j.
\]
Both chains descend, and a plateau persists by the preimage or image
recurrence. They stabilize by $d$. Write $D=D_d$, $I=I_d$ and
$C=D\cap I$. The space $D$ is backward closed and $I$ is forward closed.
For $x\in C$, stability supplies a successor in $D$; the same successor
lies in $I$ because $x$ has arbitrarily long predecessor chains. The
reverse argument supplies a predecessor in $C$. Thus
$R_C=R\cap(C\oplus C)$ has both projections onto $C$.
\begin{lemma}[Stable-core retraction]\label{rel:lem:core_retraction}
There is a linear projection $\pi:V\to C$, fixing $C$ pointwise, such that
$(x,y)\in R$ implies $(\pi x,\pi y)\in R_C$. Its kernel is a reducing
complement: $R=R_C\oplus R_{\ker\pi}$, and the second relation has zero
stable core. For endpoints in $C$, a prescribed word of forward and reverse
steps is realizable in $R$ exactly when it is realizable in $R_C$.
\end{lemma}
\begin{proof}
Choose an initial complement $V=C\oplus Q$ and let $T\subseteq Q^2$ be
the projected relation. A quotient edge can be lifted from any prescribed
starting lift: adjust an arbitrary lift by an $R_C$ edge with the required
first coordinate. The second projection gives the backward version.
If $T$ is bi-total on a subspace $M\subseteq Q$, every point of $M$ has
$d$ forward and backward steps. Lifting them from any representative puts
that representative in $D\cap I=C$. Hence $M=0$.

Put $Z=C^2/R_C$, $p(c)=[(c,0)]$ and $q(c)=[(0,c)]$. Both $p,q:C\to Z$
are surjective. The $C$-coordinates of an $R$ lift of $t\in T$ define a
well-defined linear map $\kappa:T\to Z$, since two lifts differ by $R_C$.
Writing $\alpha,\beta:T\to Q$ for the coordinate projections, consider
\[
 \Delta:\operatorname{Hom}(Q,C)\longrightarrow\operatorname{Hom}(T,Z),
 \qquad \Delta(f)=pf\alpha+qf\beta.
\]
Under the nondegenerate finite-dimensional trace pairings, its dual is
\[
 \Delta^*:\operatorname{Hom}(Z,T)\longrightarrow\operatorname{Hom}(C,Q),
 \qquad L\longmapsto\alpha Lp+\beta Lq.
\]
If $\Delta^*L=0$, let $r=\alpha L$ and $s=\beta L$. Surjectivity of $p,q$
and $rp=-sq$ give $\operatorname{im}r=\operatorname{im}s=M$.
The edges $Lz=(rz,sz)\in T$ make $T|_M$ bi-total, so $M=0$ and then $L=0$.
Thus $\Delta$ is onto. A rank-one map detects every nonzero Hom element,
giving trace-pairing nondegeneracy over every field without division by a
dimension.

Solve $\Delta f=\kappa$ and define $\pi(c+a)=c-f(a)$. For an $R$ edge,
the class of its projected pair is $\kappa(a,b)-\Delta f(a,b)=0$, proving
preservation. Linearity makes $1-\pi$ preserve $R$ as well, giving the
reducing direct sum. The complementary stable core is $C\cap\ker\pi=0$.
Zero dimensions cause no exception.
Projecting every vertex of a prescribed walk gives a walk in $R_C$ with
the same word; including a core walk gives the converse.
\end{proof}

\begin{lemma}[A full relation is an automorphism plus noise]\label{rel:lem:core_graph}
For $c=\dim C$, there are $A\in\mathrm{GL}(C)$ and a subspace $B\le C$
such that $R_C(x,y)$ holds exactly when $y-Ax\in B$.
Put $W=\sum_{j=0}^{c-1}A^jB$. Then $AW=W$, and $A$ induces an
automorphism $\bar A$ of $C/W$.
\end{lemma}
\begin{proof}
Take $B=R_C[0]$ and $N=R_C^{\mathsf T}[0]$. The relation induces
$C/N\cong C/B$, so $\dim N=\dim B$. Choose complements to $N$ and
$B$, lift the induced quotient isomorphism between them, and complete it
by any isomorphism $N\to B$. The resulting invertible $A$ has its graph
in $R_C$, which proves the displayed description. The increasing spaces
$W_j=\sum_{i=0}^{j-1}A^iB$ stabilize by $c$; a plateau is permanent.
Thus $AW\subseteq W$, and invertibility and dimension give equality.
The empty sum when $c=0$ gives $W=0$.
\end{proof}

Let $N_r$ be the nilpotent right shift on $K^r$, in coordinates
$0,\ldots,r-1$. Define $F_r=\operatorname{graph}(N_r)$,
$B_r=F_r\tr$, and
\[
 S_r=\operatorname{span}\{(e_i,e_{i+1}):0\le i<r-1\}.
\]
Thus $S_r$ is the graph of the right shift on the subspace with last
coordinate zero. In particular $S_1$ consists only of the zero pair.

\begin{lemma}[Reducing primitive presentation]\label{rel:lem:primitive_blocks}
There are finite families of positive integers $r_f,r_b,r_s$ and an
isomorphism
\[
 E:V\longrightarrow C\times T,\qquad
 T=\prod_f K^{r_f}\times\prod_b K^{r_b}\times\prod_s K^{r_s},
\]
whose first component is the projection $\pi$ of
Lemma~\ref{rel:lem:core_retraction}, such that $R$ becomes the direct product
of $R_C$, the $F_{r_f}$, the $B_{r_b}$ and the $S_{r_s}$.
In particular $\dim T=e=d-c$. The same isomorphism preserves every
prescribed signed word, its endpoints and its attainable lengths.
\end{lemma}
\begin{proof}
After the reducing core split, consider a zero-core relation $T_0$ on
an $e$-dimensional space. Its stable domain $D_0$ and stable range $I_0$
have zero intersection. The restriction to $D_0$ is a total graph
of a nilpotent map $N$. Successors in $D_0$ exist by stability; they
are unique since the multivalued part is contained in $I_0$. Every
$e$-step endpoint of this restriction belongs to both stable spaces,
so $N^e=0$.

Choose an ambient complement $Q$ to $D_0$ and let $U\le Q^2$ be the
projected relation. Its second projection $\beta:U\to Q$ is injective:
a lifted edge with target in $D_0$ has source in $D_0$ by backward
closure. Write $\alpha:U\to Q$ for its first projection. Choose a
linear section of the projection from the original relation onto $U$.
For its $D_0$ coordinates $(a,a')$, put $\kappa(u)=a'-Na$.
All original edges have exactly the form
\[
 (a+\alpha u,\ Na+\kappa u+\beta u),\qquad a\in D_0,
 \quad u\in U.
\]
Let $\ell:Q\to U$ be a left inverse of $\beta$, and set
$A_0=\alpha\ell$, $K_0=\kappa\ell$ and
\[
 f=\sum_{j=0}^{e-1}N^jK_0A_0^j.
\]
Telescoping gives $f-NfA_0=K_0$, hence
$f\beta-Nf\alpha=\kappa$. The projection $a+q\mapsto a-fq$
therefore preserves the relation and splits off the nilpotent graph.
It annihilates $I_0$: apply it to an $e$-step predecessor chain and use
$N^e=0$. The residual has stable domain zero. Apply the same construction
to its transpose to split off a transpose nilpotent graph. The remaining
relation has stable domain and stable range both zero.

For this remainder the kernel and multivalued part are zero, so it is
the graph of an injective partial map $P$. Put $D_j'=\operatorname{dom}P^j$
and $D_0'$ equal to its whole ambient space. For a sufficiently large
$e$, $D_e'=D_{e+1}'=0$. One has
\[
 P(D_{j+1}')\subseteq D_j',\qquad
 D_{j+1}'\cap P(D_{j+1}')=P(D_{j+2}').
\]
Choose $L_j$ complementing $D_{j+1}'+P(D_{j+1}')$ in $D_j'$.
For each basis vector $v\in L_j$ take the chain
$v,Pv,\ldots,P^jv$. Backward substitution in
$D_j'=L_j+D_{j+1}'+P(D_{j+1}')$ shows
\[
 D_j'=\operatorname{span}\{P^aL_r:r\ge j, 0\le a\le r-j\}.
\]
Writing $d_j=\dim D_j'$, the intersection identity gives
$\dim L_j=d_j-2d_{j+1}+d_{j+2}$. Consequently the total number of
chain vectors is $\sum_j(j+1)\dim L_j=d_0$. They span and therefore
form a basis. The formula at $j=1$ identifies the domain with the span
of the nonterminal vectors, giving precisely the partial shifts $S_{j+1}$.

For completeness, the nilpotent graphs also admit chain bases over $K$.
For a nilpotent $N$ on a $t$-dimensional space, let $K_j=\ker N^j$ and
choose $L_j$ complementing $K_{j-1}+N(K_{j+1})$ in $K_j$.
The identity $K_{j-1}\cap N(K_{j+1})=N(K_j)$ yields
$\dim L_j=2\dim K_j-\dim K_{j-1}-\dim K_{j+1}$.
The span $U$ of $v,Nv,\ldots,N^{j-1}v$ for bases of all $L_j$
is $N$-stable. The flag recursion gives the whole space as
$U+N(\text{whole space})$; iterating and using nilpotence gives $U$
as the whole space. The telescoping count $\sum_j j\dim L_j=t$
then proves independence. These are $F_j$ blocks, and transposition
gives the $B_j$ blocks. Each reducing split has inverse addition;
composing the splits and chain coordinates gives $E$. Applying $E$
and its inverse at every vertex of a walk proves the same-word assertion.
All zero-dimensional stages are omitted, so empty families cause no exception.
\end{proof}

\section{The exact language of a signed word}
For a fixed signed word with endpoint heights $0,k$ and extrema $p,q$, normalize
a label $z$ at height $h$ by $A^{-h}z$. Crossing the height edge $(s-1,s)$
in either direction contributes an arbitrary element of $A^{-s}B$.
The word realizes an actual strict core walk from $x$ to $y$ exactly when
\begin{equation}\label{rel:eq:core_word_effect}
 y-A^kx\in\sum_{s=p+1}^{q}A^{k-s}B,
 \qquad p\le\min(0,k),\quad q\ge\max(0,k).
\end{equation}
No $A$-invariance assumption on $B$ is imposed. For the empty word the noise space is zero, requiring $x=y$. To see sufficiency as well as necessity,
write each intermediate label as $A^{h_t}z_t$. At a crossing of the height
edge $(s-1,s)$, the normalized increment is an arbitrary element of
$A^{-s}B$, for either sign. Every edge between the minimum and maximum
height is crossed, and each such increment can be assigned at one of
its crossings while all other increments are zero. Summing and then
multiplying by $A^k$ gives exactly~\eqref{rel:eq:core_word_effect}.
The transient constraints below also retain the order of visits.

\begin{theorem}[Prescribed words in shift blocks]\label{rel:thm:transient_word}
Let a sign word have prefix heights $h_0=0,\ldots,h_L=k$. Put
$m=\min_t h_t$, $M=\max_t h_t$ and $M_t=\max_{u\le t}h_u$.
The word takes $x$ to $y$ in $F_r$ if and only if, for every applicable
coordinate and time,
\begin{align*}
 x_i\ne0,\quad M_t<r-i
   &\ \Longrightarrow\ h_t\ge-i,\\
 y_j\ne0,\quad h_t<k-j
   &\ \Longrightarrow\ \exists u\in\{t,\ldots,L\}:\ h_u\ge k+r-j,\\
 -m\le i\le r-1-M
   &\ \Longrightarrow\ x_i=y_{i+k}.
\end{align*}
For $B_r$, apply these conditions to the heights $-h_t$ in the same time
order. For $S_r$, the exact conditions are
\[
 x_i\ne0\ \Longrightarrow\ 0\le i+h_t<r
 \quad\text{for every }t,\qquad
 y_j=\widetilde x(j-k),
\]
where $\widetilde x$ is the zero extension of $x$ to integer indices.
A coordinate product of such blocks admits the word exactly when every
component does, including an empty product.
\end{theorem}
\begin{proof}
For $F_r$, compose the moves as coordinate boxes with copied, zero and free
slots, together with source coordinates pinned to zero. A source track
follows $i+h_t$ until its first exit: a right exit releases the track,
whereas a left exit pins it to zero. This gives the first condition.
Reversing the word and every sign gives the target condition. Tracks that
survive throughout give the last equality, whose target index is then in
range. A box is determined by its source conditions, target conditions and
surviving copy equalities, proving sufficiency as well as necessity.
Transposing the relation flips each sign. For $S_r$, neither boundary
creates or discards a nonzero value, so the intermediate labels are the
zero-extended shifts of $x$ by $h_t$. Finally, the product proof assembles
intermediate coordinates using the same sign at every step.
\end{proof}

\section{Finite word recognition and short entry}
Take the product of $R_C(x,y)\iff y-Ax\in B$ with a finite family of
$F$, $B$ and $S$ blocks, of total dimension $e$. Fix the original endpoints,
a net height $k\in\mathbb Z$ and a cap $H\in\mathbb N$. Write
$\mathcal L_{H,k}$ for the signed words realizing an actual path between
these endpoints, with every prefix height in $[-H,H]$ and final height $k$.
This definition counts each allowed relation pair as one signed step,
including equal-label pairs.

\begin{theorem}[Finite word recognizer]\label{rel:thm:finite_word_recognizer}
The language $\mathcal L_{H,k}$ is recognized exactly by a partial
deterministic transition system with five registers
$(h,m,M,p_+,p_-)$ and a finite state box of size $N$, where
\begin{equation}\label{rel:eq:recognizer_states}
 N\le (2H+1)^3(|\Theta_+|+1)(|\Theta_-|+1)
 \le (2H+1)^3(e+1)^2.
\end{equation}
Here $\Theta_+=\{k+r-j:y_j\ne0\text{ in an }F_r\text{ block}\}$ and
$\Theta_-=\{k-r+j:y_j\ne0\text{ in a }B_r\text{ block}\}$.
The accepted words and actual constrained paths have identical attainable
length sets and minima. If the language is nonempty, its minimum length
is at most $N-1$.
\end{theorem}
\begin{proof}
Initialize $(h,m,M)=(0,0,0)$ and both pending registers to empty,
then process the visit at height zero. At each letter, update $h,m,M$;
a step leaving $[-H,H]$ is undefined. Test every nonzero $S_r$ source
coordinate against its height window at every visit.
Store the current height $h$ and its historical extrema $m,M$.
The source conditions of Theorem~\ref{rel:thm:transient_word} are local tests
of these registers. A nonzero target coordinate $y_j$ in an $F_r$ block
creates the obligation to reach $k+r-j$ whenever $h<k-j$.
For a $B_r$ block, $h>k+j$ creates the obligation to reach $k-r+j$ from
above. Retain the maximum unfulfilled upward threshold in $p_+$ and the
minimum unfulfilled downward threshold in $p_-$, with a separate empty
value. At each visit, first clear thresholds met by the current height,
then add the newly triggered obligations. Process height zero as well.

An upward obligation remains precisely when some earlier trigger has had
no subsequent visit at or above its threshold; the downward statement is
dual. Taking maximum and minimum preserves this invariant. Terminal states
require $h=k$, both obligation registers empty, the survivor and target-shift
conditions of Theorem~\ref{rel:thm:transient_word}, and the core condition
\eqref{rel:eq:core_word_effect}. The same-word product theorem, valid for an
arbitrary core module, now gives the exact language equivalence.

The first three registers range over $[-H,H]$; the last two range over
$\Theta_+$ and $\Theta_-$ with their empty values. This proves the state
bound. A minimum accepted word cannot repeat a full register state:
deleting the intervening subword preserves its initialized run and final
state, hence all terminal tests. The word equivalence supplies a path
for the resulting word. Thus a minimum word has at most $N-1$ letters.
\end{proof}

The entry problem admits a stronger compression that controls the two
directions separately. Let $T$ be the transient product, and write
$n_+(w),n_-(w)$ for the numbers of positive and negative letters in a word.
For a transient vector $z$, let $\alpha_+(z)$ and $\alpha_-(z)$ be the
respective minima of these counts over actual words taking $z$ to zero;
each value is infinite when no such word exists.
For an original state $x$, the values at $z=(Ex)_T$ are exactly the
minimum signed counts for entry from $x$ into its intrinsic core $C$.

\begin{theorem}[Weighted short entry]\label{rel:thm:weighted_short_entry}
For every actual word $w$ entering $C$ from an original state $x$, there
is an actual word $w'$ from $x$ to a possibly different point of $C$ satisfying
\begin{equation}\label{rel:eq:weighted_short_entry}
 |w'|\le e=d-\dim C,\qquad
 n_+(w')\le n_+(w),\qquad n_-(w')\le n_-(w).
\end{equation}
Each finite value $\alpha_+((Ex)_T)$ or $\alpha_-((Ex)_T)$ has such an
actual entry witness of total length at most $e$. These are separate
minimizations, including zero-dimensional ambient spaces.
\end{theorem}
\begin{proof}
The coordinate map preserves the whole word and identifies core points
with $(c,0)$. Conversely, any transient entry word lifts by following
$A^{h_t}\pi x$ in the core, so it suffices to compress entry into zero in $T$.
For a nonzero $F_r$ block, let $s$ be its least nonzero coordinate and put
$a=r-s>0$, $b=s$, so $a+b=r$. By Theorem~\ref{rel:thm:transient_word}, entry
means staying above $-b$ until first reaching $a$, and eventually reaching
$a$. Later nonzero coordinates have smaller erasure thresholds and weaker
guards. A $B_r$ block instead stays below $b$ until reaching $-a$.
Nonzero $S_r$ blocks forbid entry; zero blocks impose no condition.

Choose a minimum-length entry word within the two count bounds of $w$.
Record its distinct first-erasure times and time zero. Deleting a final
suffix, or replacing a nonmonotone segment between consecutive events by
its monotone itinerary, preserves every guard and required erasure without
increasing either signed count. Minimality therefore makes the word end
at its last event and makes each segment monotone. Charge a positive
segment to an $F_r$ block first erased at its endpoint $a$. Its preceding
height is at least $-b$, giving length at most $a+b=r$; the negative case
uses the upper guard $b$. Different events charge different blocks, so
the total is at most $e$. The entry criterion supplies actual labels.
Compressing a word minimizing either signed count preserves that optimum.
\end{proof}

\section{Affine tails and the unrestricted distance}
For the original relation $R\le V\oplus V$, write
$Ex=(x_C,x_T)$ and $Ey=(y_C,y_T)$ using the word-preserving coordinate map
above. Let $D_k(x,y)$ be the minimum length of an actual $R/R\tr$ word
from $x$ to $y$ with net height $k$, or infinity if none exists, and write
$D(x,y)$ for the unrestricted actual-word minimum. Set $c=\dim C$, $d=c+e$,
$K_0=2e+c$, and $\rho(x)=q(x_C)$ for $q:C\to C/W$.
Compatibility at $k$ means $\rho(y)=\bar A^k\rho(x)$, with these fixed
endpoint projections. Minima of empty sets and sums with an infinite
entry cost are infinite.

\begin{theorem}[Exact distance normal form]\label{rel:thm:fixed_net_metric}
For $k\ge K_0$ and $k\le-K_0$, respectively,
\begin{equation}\label{rel:eq:fixed_net_tails}
 D_k(x,y)=
 \begin{cases}
 k+2\bigl(\alpha_-(x_T)+\alpha_+(y_T)\bigr),&k\ge K_0,\\
 -k+2\bigl(\alpha_+(x_T)+\alpha_-(y_T)\bigr),&k\le-K_0,
 \end{cases}
\end{equation}
provided the displayed entry costs are finite and compatibility holds;
otherwise $D_k(x,y)=\infty$. Each finite value has an actual realizing word.
For $|k|<K_0$, $D_k(x,y)$ equals the recognizer minimum at cap $6d$.

If the source cannot enter the core, every actual word from it has all
prefix heights in $(-e,e)$, so the cap-$e$ recognizer gives $D_k$ for
every $k$. If exactly one endpoint can enter, they are disconnected.
If both can enter, a fixed-net word exists exactly when compatibility
holds. These statements include zero dimensions; when $d=0$ the two
tail formulas agree at their common value $k=0$.

Over a finite field, $D(x,y)=\infty$ if $\rho(x),\rho(y)$ are in different
$\bar A$-orbits. Otherwise let $r$ be the period of $\rho(x)$ and let
$0\le k_0<r$ satisfy $\bar A^{k_0}\rho(x)=\rho(y)$. Define
\[
 k_+=K_0+((k_0-K_0)\bmod r),\qquad
 k_-=-K_0-((-K_0-k_0)\bmod r),
\]
where residues lie in $\{0,\ldots,r-1\}$, and let
$\beta(x,y)=\min_{-K_0<k<K_0}D_k(x,y)$, using the cap-$6d$ recognizer.
Then the unrestricted distance is exactly
\begin{equation}\label{rel:eq:unrestricted_metric}
 D(x,y)=\min\left\{
 \begin{aligned}
 &\beta(x,y),\\
 &k_++2\bigl(\alpha_-(x_T)+\alpha_+(y_T)\bigr),\\
 &-k_-+2\bigl(\alpha_+(x_T)+\alpha_-(y_T)\bigr)
 \end{aligned}\right\}.
\end{equation}
No core-entry promise is imposed on the endpoints. Every finite minimum
is attained by an actual original-$R$ word. If $K_0=0$, then $d=0$, the
band is empty, $r=1$ and the distance is zero.

Given exact distances in the undirected graph of $\bar A$ and a known
bound $N\ge r$, one query detects different quotient orbits. Otherwise
the period $r$ and exponent $k_0$ can be recovered with exactly
$\lfloor\log_2 r\rfloor+2\le\lfloor\log_2N\rfloor+2$ distance queries.
One may take $N=|\F|^{\dim(C/W)}$. This is a query bound; the costs of
forming matrices, powers and query encodings are separate.
\end{theorem}
\begin{proof}
The map $E$ preserves the whole signed word and its endpoints, so the
product calculation gives the original-$R$ minimum. An actual transient
word with absolute net height at least $e$ also has
a realization from its original source to zero: the $F/B$ source guards
force every nonzero track to be erased, and a nonzero $S$ track violates
its final window bound. This need not be the original realization.
For $k\ge2e$, cut a word as $uv$ at height $e$. The same $u$ enters zero
from $x_T$, and the reversed, sign-flipped $v$ enters zero from $y_T$.
Consequently $n_-(uv)\ge\alpha_-(x_T)+\alpha_+(y_T)$, giving the lower
bound through $|uv|=k+2n_-(uv)$.

Choose the two independent optimal entry words of length at most $e$,
with net heights $a,b$. Lift their core parts deterministically to
$A^a x_C,A^b y_C$. The required middle length is $t=k-a+b\ge c$.
After $c$ positive steps the noise spans $W$; compatibility and $AW=W$
therefore give the positive middle segment. Append the reversed target
entry. Its total length is exactly the positive formula. Whole-word
reversal proves the negative formula; quotient compatibility is necessary
for every word.

For compatible core points at net $t$, take $c+\max(t,0)$ positive steps
and $c+\max(-t,0)$ negative steps. Short entries give a full word of
length at most $|k|+4e+2c$, hence less than $6d$ for $|k|<K_0$.
If a small-net word leaves that band, the prefix at an outside visit and
the reversed suffix both have absolute net at least $e$, supplying entry
at both ends. The construction then gives a shorter capped word, proving
equality of minima. The boundary argument also gives the cap-$e$ assertion.
Entry is invariant along a path, and the core bridge realizes every
compatible net when both endpoints enter.

In the finite-field case, the quotient automorphism acts as a permutation
on a finite set. Its compatible exponents are exactly
$k\equiv k_0\pmod r$; if there are none, no word is possible. Among them,
$k_+$ is the least exponent at least $K_0$, and $k_-$ is the greatest
exponent at most $-K_0$. The corresponding tail costs increase with $k$
and $-k$, respectively. Thus these two candidates minimize both tails;
the remaining exponents give $\beta$. Missing entry costs make the
corresponding tails infinite, so the same minimum covers nonentering
endpoints. Each finite candidate has an actual realizing word by the
fixed-net statements. Finally, $K_0=2e+c=0$ forces $c=e=d=0$; the unique
state has period one and the empty word is optimal.

For the query assertion, a signed graph word ends at $F^k a$, where $k$
is its net height and $|k|$ is no larger than its length. A monotone word
attains length $|k|$, so the actual graph distance is
$\delta(a,b)=\min\{|k|:F^ka=b\}$, with infinity for different orbits.
Query $\delta(a,b)$ once and cache its finite value $d_0$. Starting at
$j=1$, double $j$ until $\delta(a,F^ja)<j$. The first strict drop occurs
at $j=2^{\lfloor\log_2r\rfloor}$, with value $r-j$, and recovers $r$.
Use $\lfloor\log_2N\rfloor+2$ as loop fuel. Finally, return $d_0$ if
$F^{d_0}a=b$, and $r-d_0$ otherwise; this needs no additional distance
query and includes even-period antipodes. Apply this procedure to
$F=\bar A$, $a=\rho(x)$ and $b=\rho(y)$.
\end{proof}

\section{Metric consequences and computational limits}\label{sec:relation-end}
The five-register graph is a recognizer of complete words for fixed
endpoints and net displacement. It is not a quotient of the intermediate
vector states: two prefixes with the same registers may realize different
intermediate labels. The terminal tests and the same-word theorem justify
removing repeated register states; labels may be reconstructed only after
choosing a complete accepted word.

The coordinate decomposition, invariant spaces and entry minima in the
formula are mathematical objects over the original field. The proof of
the finite recognizer specifies membership tests, and the middle band is
finite. The logarithmic query statement assumes an exact undirected
orbit-distance oracle, including an infinity answer. It counts oracle
calls, not the bit cost of preprocessing, powering, encoding queries or
reconstructing a shortest labelled path. No general polynomial bit-time
Turing equivalence, optimal compressed-path implementation or matrix-group
non-orbit certificate theorem is asserted.

Over a finite field, zero vectors and fixed points have period one.
If neither endpoint can enter the core, the finite middle band still
contains every possible connection; empty entry minima make both tails
infinite. If exactly one can enter, no connection exists. In dimension
zero the unique vector has distance zero, while fixed-net words can still
use legal loops. These conventions are part of the statements rather than
exceptions added by an implementation.

\section{Consequences and limitations}
The topology theorem is sharp in quadratic order: the affine path family
has $n+1$ control vertices and distance $n(n+3)/2$. Empty types and empty
relations are allowed and used to disable extra edges of a host control.
No classification under a full-projection or everywhere-nonempty promise
is asserted. Horizontal equivalence pairs count as single primitive steps;
an additional compressed implementation has its own expansion cost.

The guarded-action theorem is hereditary and concerns homogeneous subgroup
guards. A dependency cycle does not force a noncoset component in the full
family after additional actions are added, and it is not a computational
hardness criterion. The linear-relation theorem provides a structural
metric and an oracle-query bound, not a complete polynomial bit-time
shortest-path implementation or an optimal compressed-path producer.

The saturation appendix is restricted to binary rank-one increments and
the supplied interaction graph. Its crossing ideal is not asserted to be
the full Jacobson radical. The commuting component images can overlap
centrally; a direct product or a splitting is not inferred. The quotient
endpoint problem remains part of the theorem's output, rather than being
declared solved. None of these statements establishes general
$\mathrm{LinOrbit}_2\in\mathrm{coNP}$.

\appendix
\section{Actual saturation in binary transvection groups}\label{app:rankone}\subsection{Input and statements}
Let $V=\F_2^d$, with $d\ge0$, and let $A_1,\ldots,A_s\in\mathrm{GL}(V)$.
Assume each nonzero $N_i=A_i-\Id$ has rank one; delete the zero increments.
We continue to use $s$ for the number of remaining generators. Write
\[
 N_i=a_i b_i^{\mathsf T},\qquad a_i,b_i\ne0.
\]
Invertibility forces $b_i^{\mathsf T}a_i=0$, so $N_i^2=0$ and
$A_i^2=\Id$. Put $G=\langle A_1,\ldots,A_s\rangle$ and
$R=\F_2[G]\le\End(V)$. Let $J$ be the nonunital algebra spanned by
positive-length words in the $N_i$. Thus $R=\F_2\Id+J$ when $d>0$.
The interaction graph $\Gamma$ has vertices $1,\ldots,s$ and edges
\[
 i\longrightarrow j\quad\Longleftrightarrow\quad
 b_i^{\mathsf T}a_j=1\quad\Longleftrightarrow\quad N_iN_j\ne0.
\]
Products are ordinary matrix products; this convention fixes the edge
orientation throughout. A nonzero monomial $N_{i_1}\cdots N_{i_t}$ is
called crossing if its index sequence visits at least two strongly
connected components. Let $I$ be the linear span of all crossing
monomials. When $s=0$ set $I=J=0$ and $G=\{\Id\}$.

\begin{theorem}[Cross-component saturation]\label{sat:thm:cross}
If $\Gamma$ has $c\ge1$ strongly connected components, then $I$ is the
two-sided ideal of $R$ generated by all $N_iN_j$ with $i,j$ in different
components, and $I^c=0$. Moreover
\[
 N:=\Id+I\ \trianglelefteq\ G,
 \qquad
 \ker\bigl(G\longrightarrow(R/I)^\times\bigr)=N.
\]
Every nonzero crossing monomial $P$ has rank one and square zero, and
$\Id+P$ belongs to $G$. One can produce a monomial basis of $I$, closure
witnesses, and original-generator straight-line programs for these basis
transvections with polynomial total bit size.
\end{theorem}

\begin{theorem}[Acyclic saturation]\label{sat:thm:dag}
The following conditions are equivalent:
\begin{enumerate}
\item $\Gamma$ is acyclic;
\item $G$ is a $2$-group.
\end{enumerate}
Under these conditions $J$ is nilpotent,
\[
 G=\Id+J,\qquad |G|=2^{\dim J},\qquad Gu=u+Ju\quad(u\in V).
\]
For $s=0$ these statements have their usual trivial-group meanings.
\end{theorem}

\begin{proposition}[Component quotient and endpoints]\label{sat:prop:quotient}
For a component $C$, let $H_C\le G$ be generated by its input generators,
and write $\overline H_C$ for its actual image in $G/N$. These images
commute and generate $G/N$. The product homomorphism
\[
 \prod_C\overline H_C\longrightarrow G/N
\]
is surjective with central elementary abelian $2$-kernel. For each vector
$u$, its $N$-orbit is $\mathcal C_u=u+Iu$, and
\[
 v\in Gu\quad\Longleftrightarrow\quad
 \text{some element of }G/N\text{ sends }\mathcal C_u\text{ to }\mathcal C_v.
\]
This statement concerns affine $N$-orbits and does not replace them by
points of $V/IV$.
\end{proposition}

\subsection{Acyclic saturation}
A nonzero product of increments follows a directed path: indeed
\[
 N_{i_1}\cdots N_{i_t}
 =a_{i_1}\left(\prod_{j<t}b_{i_j}^{\mathsf T}a_{i_{j+1}}\right)
 b_{i_t}^{\mathsf T}.
\]
In an acyclic graph a path cannot repeat a vertex. Consequently all
products of length greater than $s$ vanish, and $J$ is nilpotent.
The set $\Id+J$ is therefore a group, containing every generator.

We prove the reverse containment by induction on $s$. The empty case is
immediate. Choose a sink $i$ and let $K$ be the algebra generated by the
remaining increments. Their graph is acyclic, so induction identifies
their actual group with $\Id+K$. Since $i$ is a sink, $N_iK=0$. Set
\[
 M=\F_2N_i+KN_i.
\]
Then $M^2=MK=0$, $KM\subseteq M$, and $J=K+M$: every nonzero monomial
involving $N_i$ must end in it. No direct-sum assertion is needed.
For $k\in K$, using $N_iK=0$ gives
\[
 (\Id+k)(\Id+N_i)(\Id+k)^{-1}=\Id+N_i+kN_i.
\]
All factors here are in the actual generated group. Multiplying by
$\Id+N_i$ yields $\Id+kN_i$. Because $M^2=0$, multiplication in $\Id+M$
is addition of its increments. Hence $\Id+M\le G$. Finally $MK=0$ gives
\[
 (\Id+M)(\Id+K)=\Id+(M+K)=\Id+J.
\]
This proves $G=\Id+J$ and its cardinality.

Conversely, a finite $2$-group acting on a positive-dimensional binary
space has a nonzero fixed vector: its orbits on the odd-size set
$V\setminus\{0\}$ have powers of two as sizes, so at least one has
size one. Apply the same argument successively to quotient spaces.
The resulting complete invariant flag makes every element of $G$
upper triangular with diagonal entries one. All $N_i$ are then strictly
upper triangular. A directed cycle $i_1,\ldots,i_t$ would give
\[
 \Trace(N_{i_1}\cdots N_{i_t})
 =\prod_{j=1}^t b_{i_j}^{\mathsf T}a_{i_{j+1}}=1,
 \qquad i_{t+1}=i_1,
\]
whereas every product of strictly upper triangular matrices has trace
zero. Thus there is no cycle. Dimension zero permits no nonzero
increment and is already covered. Equality $Gu=u+Ju$ follows directly
from $G=\Id+J$. This proves Theorem~\ref{sat:thm:dag}.

\subsection{Crossing monomials and the actual kernel}
The condensation of $\Gamma$ is acyclic. Multiplication on either side
by any $N_i$ sends a crossing monomial to zero or to another crossing
monomial. Hence $I$ is a two-sided ideal in $R$. Every crossing word
contains an adjacent cross-component pair, which proves the asserted
ideal-generation equality. A nonzero product of $c$ crossing monomials
would advance at least $c$ times in a condensation graph with $c$
vertices. This is impossible, so $I^c=0$.

We next construct actual group elements. If $P=N_iN_j\ne0$ crosses
components, then $N_jN_i=0$, since otherwise $i,j$ would be mutually
reachable. The square-zero relations give the exact commutator identity
\[
 [\Id+N_i,\Id+N_j]=\Id+N_iN_j,
 \qquad [g,h]=ghg^{-1}h^{-1}.
\]
A crossing monomial cannot have a nonzero cyclic closure, so it is
square zero. Suppose $P$ is crossing and $N_iP\ne0$. Then $PN_i=0$:
otherwise the index path of $P$ would be closed through $i$, putting
its already distinct components in one component. Therefore
\[
 [\Id+N_i,\Id+P]=\Id+N_iP.
\]
If $PN_i\ne0$, the reversed commutator gives $\Id+PN_i$ instead.
Starting from any cross edge inside a nonzero crossing word, extend the
substring on the left and right. All intermediate substrings are nonzero,
as follows from the displayed rank-one product formula. Induction gives
$\Id+P\in G$ for every crossing monomial $P$.

Choose a basis $P_1,\ldots,P_t$ of $I$ consisting of such monomials.
Each has rank one and square zero. Their own interaction graph is
acyclic. A directed cycle would have trace one by the same rank-one
identity, while a product lying in a nilpotent ideal is nilpotent and
has trace zero. Apply Theorem~\ref{sat:thm:dag} to the actual elements
$\Id+P_j\in G$. The algebra they generate is $I$, because they span
$I$ and $I$ is closed under multiplication. Thus
\[
 \Id+I=\langle\Id+P_1,\ldots,\Id+P_t\rangle\le G.
\]
Conjugation by $g\in G\le R^\times$ preserves $I$, since $I$ is a
two-sided ideal and $g^{-1}\in R$. This proves normality. An element
$g\in G$ maps to the identity in $R/I$ precisely when $g-\Id\in I$,
so the kernel is exactly $\Id+I$, as claimed.

\paragraph{Finite construction and encoding.}
Input matrices are dense binary arrays, with $d,s$ and vector endpoints
explicitly encoded. Handle $d=0$ before matrix iteration. Start with the
at most $s^2$ cross-edge products. Retain a basis of independent
\emph{original monomials}, not arbitrary reduced row combinations.
For each newly retained monomial, test its left and right products by
every $N_i$, retaining independent nonzero products. The process admits
at most $d^2$ basis elements. When it terminates, the span contains the
cross edges and is closed under all such multiplications, hence equals
$I$. Every admitted word has length at most $d^2+2$.

With each monomial retain the commutator construction from a cross edge.
Straight-line programs are finite directed acyclic computations using
original generators, products and inverses; previously produced nodes
may be shared. Each extension adds constantly many group gates.
Thus the basis programs and their dependencies have polynomial total
size, even though expanding all words as strings need not have
polynomial length. Exact binary Gaussian elimination gives independence
and closure witnesses. A coarse direct implementation with naive dense
matrix operations uses $O(s^2d^4+sd^6)$ bit operations, after input
reading and factor extraction. The bound counts operations on the explicit binary arrays and shared
straight-line programs described above. This completes
Theorem~\ref{sat:thm:cross}.

\subsection{The component quotient and original endpoints}
For different components, both products $N_iN_j$ and $N_jN_i$ vanish
modulo $I$. Their generator images therefore commute. It follows that
the actual component images commute and generate the quotient. If a
tuple lies in the kernel of their product map, each coordinate equals
the inverse product of the other coordinates. It consequently commutes
with its entire own component image. This proves that the product
kernel is central.

There is a stronger exponent statement. Let $K_C$ be the span in $R/I$
of positive-length monomials using only indices of $C$. Then
$K_CK_D=0$ when $C\ne D$, because every such concatenation crosses
components. Each element of $\overline H_C$ has the form $1+x_C$ with
$x_C\in K_C$. A kernel tuple satisfies $\sum_Cx_C=0$. Multiplying by
$x_C$ shows $x_C^2=0$. For two kernel tuples, multiplying the second
sum by $x_C$ likewise gives $x_Cy_C=0$. Kernel multiplication is
therefore coordinatewise addition, so the kernel is elementary abelian
of exponent at most two. This does not identify all algebra overlaps
with group relations: membership of $1+x_C$ in the actual component
image remains required. Neither injectivity of the product map nor a
split extension is asserted.

Since $N=\Id+I$, its orbit of $u$ is exactly $u+Iu$. Normality makes
$G/N$ act on these affine orbits. If $v=gu$, then $g$ sends the orbit
of $u$ to that of $v$. Conversely, if $g\mathcal C_u=\mathcal C_v$,
then $gu$ lies in the $N$-orbit of $v$, so some $n\in N$ has $ngu=v$.
This proves Proposition~\ref{sat:prop:quotient} on the original endpoints.

The coarser vector-space quotient can lose an answer. In dimension four,
take generators $\Id+E_{12}$ and $\Id+E_{23}$. Here
$I=\F_2E_{13}$, so $IV=\F_2e_1$. Both $u=e_4$ and $v=e_4+e_1$
are fixed by $G$, and the original query is NO. They nevertheless have
the same image in $V/IV$. Their actual affine $N$-orbits are distinct
singletons, which the proposition retains.

\subsection{Acyclic orbit tests, certificates and the rank boundary}
In the acyclic case one need not construct the whole algebra $J$.
The space $W=Ju$ is the least subspace containing every $N_iu$ and
invariant under every $N_i$. Indeed it is spanned by the vectors
$N_{i_1}\cdots N_{i_t}u$ of positive length. Start with the vectors
$N_iu$ and repeatedly apply every input map to each newly admitted
basis vector. At most $d$ independent vectors are admitted.
Naive binary matrix-vector products and elimination give $O(sd^3)$
bit operations after input reading. Factoring rank-one increments and
building the interaction graph costs, for example,
$O(sd^2+s^2d)$. These are literal binary linear-algebra procedures;
no group enumeration or search for a shortest word is involved.
Theorem~\ref{sat:thm:dag} gives
\[
 v\in Gu\quad\Longleftrightarrow\quad v-u\in W.
\]

If the answer is NO, supply a basis of $W$ and a binary linear functional
$\ell$ vanishing on $W$ with $\ell(v-u)=1$. Check every original
condition $N_iu\in W$ and $N_iW\subseteq W$, and check the functional.
These conditions make $u+W$ invariant under every generator; hence
certificate soundness does not require acyclicity. For acyclic inputs,
saturation supplies completeness. A basis and one functional use
$O(d^2)$ bits. Empty generators give $W=0$ and singleton orbits.
This is a promised-class certificate theorem, not a general binary
matrix-group NONORBIT result.

The rank-one condition is essential even for a commuting $2$-group.
On $\F_2^4$ put
\[
 N=E_{21}+E_{43},\qquad M=E_{31}+E_{42}.
\]
Both have rank two, $N^2=M^2=0$, and $NM=MN=E_{41}$. The generated
group has the four distinct elements
\[
 \Id+aN+bM+abNM\qquad(a,b\in\F_2),
\]
while its increment algebra is the three-dimensional space
$\langle N,M,NM\rangle$, whose algebra group has eight elements.
For $u=e_1$ its actual orbit is
\[
 \{(1,a,b,ab):a,b\in\F_2\}.
\]
The sum of these four points is $e_4\ne0$, so this four-point set is
not affine. Its algebra envelope also contains $(1,1,1,0)$, which the
group cannot reach. This example does not give a lower bound for
arbitrary certificate languages.

\section{Graph isomorphism in a linearly primitive binary action}
\label{app:primitive-gi}
Irreducibility and linear primitivity are promises about the carrier, not
about the complexity of its endpoint orbits. We give an explicit family
in which graph isomorphism persists under both promises. The representation
is a classical Specht module; the point here is the simultaneous promises
and the original-coordinate orbit interface.

Eulerian graph isomorphism is already GI-complete in the construction of
Booth and Colbourn~\citep{boothcolbourn1979}, Section6.7. Two-generator
permutation-orbit hardness is also classical: Lin and Zhou~\citep{linzhou2014},
Proposition6.1 of their first preprint, use the cycle and transposition on
adjacency-matrix coordinates. The graph model of the module below is used by
Fawcett, O'Brien and Saxl~\citep{fawcett2016}, Section4.2, in their analysis
of regular orbits. We supply proofs of the module properties, including
linear primitivity, and of the exact reduction needed here. A regular
orbit statement or primitivity of an associated affine permutation group
is a different assertion from linear primitivity of this module.

Let $n\ge7$, $n\equiv3\pmod4$, and let $E_n$ be the binary vector space
with basis $e_{ij}$ indexed by unordered pairs of distinct vertices in
$[n]$. Define
\[
 \partial e_{ij}=e_i+e_j,\qquad \epsilon(e_{ij})=1,
 \qquad U_n=\ker\partial\cap\ker\epsilon.
\]
Thus a vector in $U_n$ is the edge indicator of a graph with every degree
even and with an even number of edges. The symmetric group acts by
permuting the vertex labels.

\begin{theorem}\label{thm:primitive-gi}
For every such $n$, $U_n$ has dimension $D=n(n-3)/2$ and is a faithful,
absolutely irreducible $\F_2S_n$-module. Its action is linearly primitive
over $\F_2$: there is no decomposition into two or more nonzero direct
summands permuted by the group. In deterministic binary coordinates,
the images of $(1\,2)$ and $(1\,2\,\cdots\,n)$ generate this action.
The endpoint orbit problem in this canonical family is polynomial-time
equivalent to graph isomorphism. From two graphs with $v$ vertices, the
forward reduction produces two dense binary generator matrices and two
endpoints with $O((v+1)^4)$ total output bits.
\end{theorem}

\subsection{The carrier and absolute irreducibility}
The image of $\partial$ is the coordinate-sum-zero space, of dimension
$n-1$, since the vectors $e_i+e_n$, $i<n$, form a basis. The cycle space
$\ker\partial$ has the triangles through vertex $n$ as a basis: eliminate
each non-$n$ edge using its triangle, after which a cycle supported on a
star must be zero. Each triangle has $\epsilon=1$. Consequently $\epsilon$
is nonzero on that cycle space and $\dim U_n=\binom n2-n$.

The same argument works over every field extension $K/\F_2$.
Four-cycle vectors span $(U_n)_K$. Indeed, write a vector as a sum of
triangles with coefficient sum zero; after fixing one triangle, it is a
sum of differences of pairs of triangles. The graph of three-element
vertex sets under changing one vertex is connected. Adjacent triangles
share an edge and their sum is a four-cycle; telescoping proves the claim.

Let $0\ne W\le(U_n)_K$ be stable. A vector fixed by all transpositions is
constant on edges. Since $\binom n2$ is odd, no nonzero constant edge
vector lies in $U_n$. Some transposition therefore moves a nonzero vector
$z\in W$; relabel so that it is $(1\,2)$. Then
\[
 x=z+(1\,2)z=\sum_{i\ge3}\alpha_i(e_{1i}+e_{2i})\ne0,
 \qquad \sum_{i\ge3}\alpha_i=0.
\]
The sum equation follows from the two boundary equations for $z$.
Because $n-2$ is odd, the coefficients cannot all be equal unless all are
zero. Choose $i,j$ with $\alpha_i\ne\alpha_j$. Applying $1+(i\,j)$ to $x$
and dividing by $\alpha_i+\alpha_j$ puts the corresponding four-cycle in
$W$. Its $S_n$-orbit consists of all four-cycles, so $W=(U_n)_K$.
This proves absolute irreducibility. An element acting trivially on $U_n$
fixes every four-cycle and hence its four-element support. For $n\ge5$,
the intersection of all four-element subsets containing a given vertex is
that vertex, so the permutation is the identity. The action is faithful.

\subsection{Excluding direct-sum systems of imprimitivity}
For a transposition $t=(1\,2)$, the preceding equations give
\[
 (1+t)U_n=\left\{\sum_{i\ge3}\alpha_i(e_{1i}+e_{2i}):
                       \sum_{i\ge3}\alpha_i=0\right\},
 \qquad \operatorname{rank}(1+t)=n-3.
\]
For surjectivity, take distinct $i,j\ge3$ and a vertex
$k\notin\{1,2,i,j\}$. The four-cycle
$e_{1i}+e_{ik}+e_{kj}+e_{j1}$ maps under $1+t$ to
$e_{1i}+e_{2i}+e_{1j}+e_{2j}$. These pair differences span the displayed
space. For disjoint transpositions $s=(1\,2)$ and $t=(3\,4)$,
\[
 (1+s)(1+t)z=(z_{13}+z_{14}+z_{23}+z_{24})
                         (e_{13}+e_{14}+e_{23}+e_{24}),
\]
so the rank of this product on $U_n$ is at most one.

Suppose $U_n=\bigoplus_{j=1}^kV_j$ is a nontrivial system of direct-sum
blocks. Irreducibility makes the blocks transitive, of common dimension
$b=D/k$. If $b=1$, the sum of the unique nonzero vectors of the binary
lines is a nonzero invariant vector, a contradiction. Hence $b\ge2$.
Let $H$ stabilize one block. If disjoint $s,t$ are outside $H$ and $st$ is
also outside $H$, their Klein four-group sends this block to four distinct
blocks. On the first block, $(1+s)(1+t)$ has the original vector as its
projection back to that block, so it is injective there. This contradicts
its rank at most one. Therefore
\begin{equation}\label{eq:primitive-subgroup-condition}
 s,t\notin H\text{ disjoint transpositions}\quad\Longrightarrow\quad st\in H.
\end{equation}

Define $i\sim j$ if $i=j$ or $(i\,j)\in H$. Conjugating transpositions
shows that this is an equivalence relation; $H$ preserves its partition.
A class $C$ of size between $3$ and $n-2$ is impossible: choose distinct
$a,b\in C$ and $c,d\notin C$. The cross transpositions lie outside $H$, so
$(a\,c)(b\,d)\in H$ by~\eqref{eq:primitive-subgroup-condition}. It fixes a
third vertex of $C$ while moving two outside, contradicting preservation
of the partition. A class of size two is also impossible. If two outsiders
are in distinct classes, the same double transposition sends the two-class
to a nonclass; otherwise all outsiders form one class of size $n-2$, already
excluded. Thus if $H$ contains a transposition, its partition has either
one class or an $(n-1)$-class and one singleton. It follows that $H=S_n$
or $H=S_{n-1}$. If it contains no transposition, condition
\eqref{eq:primitive-subgroup-condition} puts every double transposition in
$H$. They generate $A_n$: a three-cycle is a product of two double
transpositions using a disjoint auxiliary pair. Adjoining an odd permutation
would give $S_n$, so in this case $H=A_n$.

The case $H=S_n$ gives only one block. If $H=A_n$, there are two blocks,
interchanged by each transposition; hence its displacement rank is $D/2$,
strictly greater than $n-3$ for $n>4$. If $H=S_{n-1}$, there are $n$ blocks
of dimension $b=(n-3)/2$. A transposition exchanges one pair, contributing
rank $b$. Its centralizer is transitive on the other $n-2$ blocks, so the
restriction to each has a common nonnegative integer rank $a$. Consequently
\[
 n-3=b+(n-2)a,\qquad a=\frac{n-3}{2(n-2)}\in(0,1),
\]
a contradiction. This proves linear primitivity over the original binary
field; no assertion of primitivity after arbitrary scalar extension is
needed.

\subsection{The original-coordinate graph reduction}
For input graphs with unequal vertex counts or unequal edge counts, use
the fixed NO instance on $U_7$ with source zero and target one four-cycle.
Otherwise let $v,m$ be the common vertex and edge counts. Pad with isolated
vertices to the least $n\ge\max(v,4)$ satisfying $n\equiv2-2m\pmod4$, and
set $t=n+(m\bmod2)$. Add an apex adjacent to each odd-degree old vertex,
and attach $t$ triangles to the apex, each using two fresh vertices.
If $o$ is the number of odd-degree old vertices, then $o$ is even and the
result has
\[
 N=n+1+2t\equiv3\pmod4,\quad N\ge7,
 \qquad m+o+3t\equiv0\pmod2.
\]
Every degree is even. The apex has degree $o+2t\ge2n$, whereas every other
vertex has degree at most $n$ or two, so it is uniquely recognizable.

An input isomorphism extends to the new graphs. Conversely an output
isomorphism identifies the apex; deleting it leaves the padded input graph
disjoint from $t$ copies of $K_2$. Cancel the common $K_2$ multiplicities,
then the common isolated-vertex padding, to recover an input isomorphism.
This cancellation remains valid when an input itself has isolated edges.
Thus the output edge indicators $x,y$ lie in the same $U_N$ and are
$S_N$-equivalent exactly for isomorphic inputs.

Fix a deterministic Gaussian column basis $B$ of $U_N$ and a left inverse
$R$ with $RB=I_D$. For the edge permutation matrix $\Pi_\pi$, put
\[
 A_\pi=R\Pi_\pi B,\qquad \Pi_\pi B=BA_\pi.
\]
The two original matrices $A_{(1\,2)}$ and $A_{(1\,\cdots\,N)}$ generate the
faithful restricted action. Use endpoints $Rx,Ry$; the identities $BRx=x$
and $BRy=y$ bind them to the original graph indicators. Since $N=O(v+1)$
and $D=O((v+1)^2)$, the matrices and endpoints have $O((v+1)^4)$ bits and
are constructible in polynomial time. This output-size estimate is not
a claim of quartic running time. In the reverse direction, every endpoint
in this canonical family decodes by $B$ to an even-degree, even-edge graph;
orbit equality is exactly graph isomorphism. This proves
Theorem~\ref{thm:primitive-gi} at the stated promised-family scope.

If an input graph has $i$ isolated vertices and $k$ isolated edges, and
$p=n-v$ isolated vertices are padded, its encoded endpoint stabilizer has
order
\[
 |\operatorname{Aut}(\Gamma)|\,
 \frac{(i+p)!}{i!}\,2^t\,\frac{(k+t)!}{k!}.
\]
The apex is fixed. After deleting it, the neighbor mark on old vertices is
their old degree parity, preserved by all input automorphisms. Added $K_2$
components have both vertices marked just like old isolated edges; padding
vertices are unmarked singletons. Their changed multiplicities give the
formula. The unknown automorphism-order factor has not been removed.

The theorem exhibits global endpoint compatibility inside a known fixed
family of generated groups, with order $N!$ known in advance. It does not
infer a short graph-nonisomorphism certificate or a general polynomial-time
orbit algorithm from the structural promises.

\section{An orbit state with large MPS bond in every original-bit order}
\label{app:mps}
An exact orbit can have a short recognition algorithm and an efficient
quantum preparation, while a prescribed tensor format needs exponential
size even for approximation. We prove such a bound for the permutation-matrix
orbit. The state and its efficient preparation are already explicit in
Fefferman and Umans~\citep{feffermanumans2016}, Lemma1 and Theorem28. The
bound below concerns its Schmidt weights across every balanced partition
of the original matrix-entry qubits.

\subsection{State, input and approximation convention}
Let $n\ge2$ and let $S_n$ act on $\operatorname{Mat}_n(\F_2)$ by left
multiplication. In column vectorization two original generators are
$I_n\otimes P_{(1\,\cdots\,n)}$ and $I_n\otimes P_{(1\,2)}$.
The source is $I_n$ and its orbit is exactly the set of permutation matrices.
A target belongs to this orbit precisely when each row and column has
exactly one entry equal to one, with these sums taken in the integers.
Two dense generators and the endpoints use $L=\Theta(n^4)$ bits.
On the $n^2$ original matrix-entry qubits define
\[
 |\operatorname{Perm}_n\rangle
       =\frac1{\sqrt{n!}}\sum_{\sigma\in S_n}|P_\sigma\rangle.
\]
A balanced cut chooses exactly $\lfloor n^2/2\rfloor$ cells on its first
side. Schmidt weights are squared Schmidt coefficients. Throughout this
appendix an MPS has open boundary conditions; bond dimension $B$ bounds
its Schmidt rank at each chain cut. Approximation of a normalized pure
state means squared overlap at least $1-\varepsilon$, where
$0\le\varepsilon<1$. The bit ordering is arbitrary, but the tensor factors
are these original entry qubits.

\begin{theorem}[Every-order approximation obstruction]\label{thm:mps-all-order}
At every balanced original-cell cut of $|\operatorname{Perm}_n\rangle$,
the largest Schmidt weight satisfies
\[
 \lambda_{\max}\le2\exp(-n/512).
\]
Consequently every normalized open-boundary MPS of squared overlap at
least $1-\varepsilon$, in any ordering of the original entry qubits, has
\[
 B\ge\frac{1-\varepsilon}{2}\exp(n/512).
\]
For fixed accuracy its required bond is $2^{\Omega(n)}$, equivalently
$2^{\Omega(L^{1/4})}$ in the dense original orbit input above.
The state nevertheless has a polynomial-size quantum preparation using
computable rotations and reversible gates.
\end{theorem}
The small-$n$ numerical estimate may be vacuous. The claim is about this
format and these tensor factors; it does not lower-bound general quantum
circuits or representations after arbitrary coordinate changes.

\subsection{The exact profile spectrum}
Color the chosen cells red and the others blue. In a permutation matrix,
let $R$ and $C$ be the row and column sets covered by its red entries.
Necessarily $|R|=|C|=k$. For a fixed profile $(R,C)$, let $a_{R,C}$ be the
number of red perfect matchings between $R$ and $C$, and let $b_{R,C}$ be
the number of blue perfect matchings between their complements.
Every such red matching combines with every such blue matching to form
a unique permutation. The coefficient flattening therefore has an
all-ones rectangle of dimensions $a_{R,C}\times b_{R,C}$, scaled by
$1/\sqrt{n!}$. Distinct profiles have disjoint row supports and disjoint
column supports: either half of a permutation identifies its used row
and column sets. Thus the nonzero Schmidt weights are precisely
\begin{equation}\label{eq:mps-profile-weights}
 \lambda_{R,C}=\frac{a_{R,C}b_{R,C}}{n!}.
\end{equation}
In particular one profile has rank one, regardless of its number of
partial matchings. Equation~\eqref{eq:mps-profile-weights} is also the
probability that a uniform random permutation has profile $(R,C)$.

For comparison, when the cut consists of $k$ complete rows, these profiles
are indexed only by their chosen $k$-element column sets. The state has
the Schmidt decomposition
\[
 |\operatorname{Perm}_n\rangle
  =\binom nk^{-1/2}\sum_{|C|=k}|\alpha_C\rangle|\beta_{C^c}\rangle,
\]
where the vectors are normalized uniform partial matchings, with disjoint
supports. This gives flat weight $\binom nk^{-1}$ and exact rank
$\binom nk$. The maximum squared overlap with a rank-$B$ normalized state
at that cut is $\min(1,B/\binom nk)$. A row cut alone, however, would not
prove the assertion for every ordering of the individual bits.

\subsection{A weight bound for every balanced cell cut}
For a uniform permutation $\sigma$, let $K$ be its number of red selected
cells. Since each cell is used with probability $1/n$,
\[
 \mathbb E K=\frac{\lfloor n^2/2\rfloor}{n}.
\]
Expose $\sigma$ row by row and let $M_j$ be the conditional expectation of
$K$ after row $j$. Given two choices for the next column, couple the
remaining uniform completions by swapping those two column values.
Only two rows' selected cells change, so the corresponding conditional
means differ by at most two. Their average is the preceding conditional
mean. Hence $|M_j-M_{j-1}|\le2$.

Here the required tail estimate follows directly from exponential moments.
A conditionally centered increment $X\in[-2,2]$ satisfies the chord bound
\[
 \mathbb E(e^{tX}\mid\text{past})\le\cosh(2t)\le e^{2t^2}.
\]
The last inequality follows by comparing the series coefficients, using
$(2j)!\ge2^j j!$. Iterating conditional expectations and then applying
Markov's inequality with $t=u/(4n)$ gives
\[
 \Pr\{|K-\mathbb EK|\ge u\}\le2\exp(-u^2/(8n)).
\]
For $n\ge2$, leaving $[n/4,3n/4]$ entails deviation at least $n/8$ from
the displayed mean. Therefore
\begin{equation}\label{eq:mps-tail}
 \Pr\{K\notin[n/4,3n/4]\}\le2\exp(-n/512).
\end{equation}
No independence between the row exposures has been assumed.

For a central profile of size $k\in[n/4,3n/4]$, its event implies
$\sigma(R)=C$, whence
\[
 \lambda_{R,C}\le\Pr\{\sigma(R)=C\}
       =\binom nk^{-1}\le2^{-n/4}.
\]
Indeed $\binom nk\ge2^{\min(k,n-k)}$: choose one vertex from each of
$\min(k,n-k)$ disjoint pairs and use complement symmetry when necessary.
Every noncentral profile has probability at most the whole tail in
\eqref{eq:mps-tail}. Since $2^{-n/4}\le2e^{-n/512}$, this proves the
maximum-weight assertion of Theorem~\ref{thm:mps-all-order}.

For any bipartite normalized state $|\psi\rangle$ with largest Schmidt
weight $\lambda_{\max}$, a normalized rank-$B$ vector has its first-factor
support in some $B$-dimensional subspace $W$. Cauchy--Schwarz gives
\[
 |\langle\phi|\psi\rangle|^2
  \le\| (\Pi_W\otimes I)|\psi\rangle\|^2
  =\operatorname{Tr}(\Pi_W\rho_A)\le B\lambda_{\max}.
\]
Every ordering of the original bits has a balanced middle cut. Apply
this inequality there to obtain the bond bound. It allows arbitrary
complex amplitudes in the approximant, not only nonnegative ones.

\subsection{Efficient preparation and the scope of the separation}
For completeness, the efficient preparation can be seen through the
classical factorial normal form. With $c_j=(1\,\cdots\,j)$, each permutation
has a unique expression
\[
 \sigma=c_n^{a_n}\cdots c_2^{a_2},\qquad0\le a_j<j.
\]
The value $\sigma(n)$ determines $a_n$, because the remaining factors fix
$n$. Strip that left factor and recurse; this also gives a polynomial-time
decoder from the permutation matrix to the digit list.
Prepare independent uniform digit registers, reversibly compute their
permutation matrix, then compute the inverse map from that matrix and
subtract the digits. The register is erased and the remaining state is
exactly $|\operatorname{Perm}_n\rangle$. This is the invertible-injection
construction of Fefferman--Umans~\citep{feffermanumans2016}.

A uniform interval $[0,j)$ can be prepared by binary-prefix conditional
rotations whose squared branch amplitudes are rational ratios of interval
sizes. At each depth at most one prefix is partially filled; full subtrees
use Hadamards and empty ones have zero amplitude. Thus polynomially many
computable rotations suffice, together with polynomial reversible
arithmetic. Preparation is exact in this rotation model and approximate
to arbitrary accuracy with a fixed universal gate set. No exact
Clifford+$T$ preparation is required.

The closest classical rectangle arguments include the balanced-matching
bounds of Briquel, Koiran and Meer~\citep{briquel2011}, Section4.1,
and exact PERM read-once lower bounds recorded by
Sauerhoff~\citep{sauerhoff2000}, Section5.3. Counting many nonzero profiles
or proving exact decision complexity alone does not control their weights.
Here concentration at every half-cell partition provides the additional
uniform approximation bound.

The permanent states studied by L\^e, Cai, Wu and Scarani~\citep{le2013}
have permanent amplitudes on binary matrices. Their local-filter and
tree-size framework concerns a related representation; an invertible
nonunitary filter need not preserve normalized fidelity.
The MPS-under-permutations results of Florido-Llin\`as et al.
\citep{florido2025} impose additional tensor hypotheses and ask for small
representations in all orders. The present conclusion instead gives an
exponentially costly middle cut in each order of this explicit state.
The efficient orbit test and preparation remain compatible with this
representation-format obstruction.

\end{document}